\documentclass[11pt,a4paper]{article}

\usepackage[T1]{fontenc}
\usepackage{lmodern}
\usepackage{microtype}
\usepackage[a4paper,margin=3cm,includefoot]{geometry}
\usepackage{amsmath,amsfonts,amsthm,amssymb}
\usepackage{graphicx}
\usepackage{enumitem}
\usepackage{tikz}
\usepackage{caption}
\usepackage[section]{placeins}
\usepackage{cite}
\usepackage[hidelinks]{hyperref}
\usetikzlibrary{calc}

\numberwithin{equation}{section}
\newtheorem{theorem}{Theorem}[section]
\newtheorem{lemma}[theorem]{Lemma}
\newtheorem{proposition}[theorem]{Proposition}
\newtheorem{corollary}[theorem]{Corollary}
\newtheorem{definition}[theorem]{Definition}
\theoremstyle{remark}
\newtheorem{remark}[theorem]{Remark}

\DeclareMathOperator{\diam}{diam}
\newcommand{\GraphFigureWidth}{0.96\textwidth}
\tikzset{
  vertex/.style={circle,draw,fill=white,minimum size=4mm,inner sep=0pt},
  Hedge/.style={thick,black},
  Gedge/.style={thick,dashed,black}
}
\hypersetup{pdftitle={Regular Graphs with Constant Positive Lin--Lu--Yau Curvature},
  pdfauthor={Weihua He, Zijie Huang, Chao Yang, Wei Yuan},
  pdfsubject={Constant positive Lin--Lu--Yau curvature on regular graphs and a sharp bound on their order},
  pdfkeywords={Lin--Lu--Yau curvature, regular graphs, complement graphs, matchings, Moore graphs, strongly regular graphs}}

\title{Regular Graphs with Constant Positive Lin--Lu--Yau Curvature}
\author{Weihua He$^{a}$,\quad Zijie Huang$^{a}$\thanks{Corresponding author.},\quad
Chao Yang$^{b}$,\quad Wei Yuan$^{c}$\\[6pt]
\small $^{a}$School of Mathematics and Statistics,\\
\small Guangdong University of Technology, Guangzhou, China\\[3pt]
\small $^{b}$School of Mathematics and Statistics,\\
\small Guangdong University of Foreign Studies, Guangzhou, China\\[3pt]
\small $^{c}$School of Mathematics, Sun Yat-sen University, Guangzhou, China}
\date{}
\makeatletter
\renewcommand{\@maketitle}{%
  \newpage\null\vskip 1em%
  \begin{center}%
    {\LARGE\@title\par}%
    \ifx\@author\@empty\else
      \vskip 1.5em%
      {\large\lineskip .5em%
       \begin{tabular}[t]{c}\@author\end{tabular}\par}%
    \fi
    \ifx\@date\@empty\else\vskip 1em{\large\@date\par}\fi
  \end{center}\par\vskip 1em}
\makeatother
\begin{document}
\maketitle

\begin{abstract}
We study the classification of regular graphs with constant positive
Lin--Lu--Yau curvature. Let $G$ be a connected $d$-regular graph of
order $n\ge2$, and set $K_0=(2d+2-n)/d$ and $k=n-1-d$.
We show that $G$ has constant curvature $K_0>0$ if and only if it
is a complete multipartite graph with equal part sizes or a join of
independent triples and $5$-cycles of total order at least five.
We also classify the graphs with constant curvature $K_0+1/d>0$.
They are precisely the strongly regular graphs with parameters
$(n,d,2d+1-n,\mu)$ (i.e., adjacent vertices have
$2d+1-n$ common neighbors and distinct nonadjacent vertices have
$\mu$ common neighbors) and $k\ge3$, the complement of the circulant
graph $C_{13}(1,5)$, and the graph obtained by replacing each vertex
of a $5$-cycle by an independent pair.
Finally, if the minimum curvature over all edges of $G$ is $K_0+s/d$
with $s>0$, then $n\le k+1+k(k-1)/s$.
Equality holds if and only if $\overline G$ is strongly regular with
parameters $(n,k,0,s)$ and $k>2s$. In this case the curvature is constant.
\end{abstract}


\section{Introduction}\label{sec:introduction}

Ollivier~\cite{Ollivier2009} defined Ricci curvature for Markov chains
on metric spaces by comparing the distance between two points with
the Wasserstein distance between their one-step transition measures.
On a graph, the shortest-path metric and a random walk provide the
two ingredients of this definition. Lin, Lu, and Yau~\cite{LinLuYau2011}
considered the walk that stays at its current vertex with probability
$p$ and otherwise moves to a uniformly chosen neighbor. They defined
a curvature by dividing the Ollivier curvature of this walk by $1-p$
and taking the limit as $p$ tends to one.

Unless otherwise specified, \emph{curvature} refers to Lin--Lu--Yau
curvature. We denote the curvature of a pair of distinct vertices
$x,y$ of $G$ by $\kappa_G(x,y)$. We say that $G$ has
\emph{constant curvature $K$}, and write $\kappa_G\equiv K$, if
$\kappa_G(x,y)=K$ for every edge $xy$ of $G$.
We study how the value of a positive constant curvature restricts
the structure of a regular graph.

Curvature relates the local structure of a graph to its global
properties. Jost and Liu~\cite{JostLiu2014} established bounds on
Ollivier curvature in terms of local clustering. For Lin--Lu--Yau
curvature, Chen, Liu, and You~\cite{ChenLiuYou2025} proved that the
edge-connectivity of a finite connected graph with positive curvature
equals its minimum degree. Liu and Xia~\cite{LiuXia2026} extended
this result to nonnegative curvature.

For a $d$-regular graph on $n$ vertices, Hehl~\cite[Theorem~1.2]{Hehl2026}
proved that $d>2n/3-2$ guarantees positive Lin--Lu--Yau curvature on
every edge. Other sufficient conditions for positivity involve forbidden
subgraphs of the complement or the number of edges of the
graph~\cite{ChenLiuYou2026,ChenLiuYouExtremal2026}.
Lu and Wang~\cite{LuWang2026} proved that a positively curved planar
graph of minimum degree at least three has maximum degree at most $17$.
Brooks et al.~\cite{Brooks2026} classified the cubic graphs and the
regular planar graphs with positive curvature. They also proved that
a positively curved $d$-regular graph is $3$-connected for $d\ge3$.
Under suitable minimum degree assumptions, Lu~\cite{LuTopological2026,LuEven2026}
bounded the maximum degree of positively curved graphs by excluding
a topological clique or an even cycle of a given length.
In particular, a connected $C_6$-free graph with positive curvature
and minimum degree at least three has maximum degree at most eight,
and this bound is sharp~\cite{LuEven2026}.

A graph is \emph{Ricci-flat} if its curvature vanishes on every edge.
The original classification of connected Ricci-flat graphs of girth
at least five by Lin, Lu, and Yau~\cite{LinLuYau2014} omitted the
Triplex graph. Cushing et al.~\cite{CushingCubic} showed that the
Petersen graph, the Triplex graph, and the dodecahedral graph are
precisely the cubic graphs in this class. They also corrected the
general classification in an erratum~\cite{CushingErratum}.
For girth four, He et al.~\cite{HeEtAl2021} classified the Ricci-flat
graphs whose $4$-cycles are pairwise vertex-disjoint.

Hehl~\cite{Hehl2025} and, independently, Huang, He, and
Zhang~\cite{HHZ2025} proved that a connected graph of order $n\ge3$
has curvature at least one on every edge if and only if its minimum
degree is at least $n-2$. Huang, He, and Zhang also showed that a
join of independent triples and $5$-cycles of total order $n\ge5$
has constant curvature $(n-4)/(n-3)$. Our first result proves the
converse for $(n-3)$-regular graphs and gives the corresponding
characterization for every other degree.

All graphs in this paper are finite, simple, and undirected.
A $d$-regular graph of order $n$, where $0<d<n-1$, is
\emph{strongly regular} with parameters $(n,d,\lambda,\mu)$ if
every pair of adjacent vertices has $\lambda$ common neighbors
and every pair of distinct nonadjacent vertices has $\mu$ common
neighbors~\cite{BrouwerVM}.

For a $d$-regular graph $G$ of order $n$ with $d\ge1$, we write
\[
 H=\overline G,\qquad k=n-1-d,\qquad K_0=\frac{2d+2-n}{d}.
\]
Thus $H$ is $k$-regular and $dK_0=d+1-k=n-2k$. In particular,
$K_0=(n-4)/(n-3)$ when $d=n-3$.

\begin{theorem}\label{thm:base}
Let $G$ be a connected $d$-regular graph of order $n\ge2$.
Then $G$ has constant Lin--Lu--Yau curvature $K_0>0$ if and only if
one of the following holds:
\begin{enumerate}[label=\textup{(\roman*)},leftmargin=2.5em]
\item $d=n-3$, $n\ge5$, and $G$ is a join of one or more graphs,
each an independent triple or a $5$-cycle;
\item $d\ne n-3$ and $G$ is a complete multipartite graph with all
parts of size $n-d$.
\end{enumerate}
\end{theorem}

By Bourne et al.~\cite[Remark~5.6]{Bourne2018}, the curvature of
each edge of a $d$-regular graph is an integer multiple of $1/d$.
The next multiple above $K_0$ is $K_0+1/d$. At this value, all but
two of the graphs in our classification are strongly regular.

In the \emph{circulant graph} $C_{13}(1,5)$, each vertex
$i\in\{0,1,\ldots,12\}$ is adjacent to $i\pm1$ and $i\pm5$,
with indices taken modulo $13$. The graph $C_5[\overline K_2]$
is obtained from a $5$-cycle by replacing each vertex with two
nonadjacent vertices and each edge with all four edges between
the corresponding pairs.

\begin{theorem}\label{thm:unit}
Let $G$ be a connected $d$-regular graph of order $n\ge2$.
Then $G$ has constant Lin--Lu--Yau curvature
\[
 \kappa_G\equiv K_0+\frac1d=\frac{2d+3-n}{d}>0
\]
if and only if one of the following holds:
\begin{enumerate}[label=\textup{(\roman*)},leftmargin=2.5em]
\item $k\ge3$ and $G$ is strongly regular with parameters
$(n,d,2d+1-n,\mu)$ for some $\mu$;
\item $n=13$, $d=8$, and $G\cong\overline{C_{13}(1,5)}$;
\item $n=10$, $d=4$, and $G\cong C_5[\overline K_2]$.
\end{enumerate}
In all three cases, $\diam(G)=2$.
\end{theorem}

Our third result requires only that the curvature of every edge
exceed $K_0$. It gives a sharp bound on the order of $G$ without
assuming that the curvature is constant.

\begin{theorem}\label{thm:order}
Let $G$ be a connected $d$-regular graph of order $n\ge2$, and let
$k=n-1-d$. For the Lin--Lu--Yau curvature $\kappa_G$, set
\[
 s=d\left(\min_{xy\in E(G)}\kappa_G(x,y)-K_0\right).
\]
If $s>0$, then $s$ is an integer and
\[
 sd\le k(k-1),\qquad\text{or equivalently,}\qquad
 n\le k+1+\frac{k(k-1)}s.
\]
Equality holds if and only if $\overline G$ is strongly regular with
parameters $(n,k,0,s)$ and $k>2s$. In this case every edge of $G$
has curvature $K_0+s/d$.
\end{theorem}

For comparison, Lin, Lu, and Yau~\cite[Theorem~4.3]{LinLuYau2011}
proved that a connected graph of maximum degree $\Delta$ with
curvature at least $K>0$ on every edge has order at most
\[
 1+\sum_{j=1}^{\lfloor 2/K\rfloor}
 \Delta^j\prod_{i=1}^{j-1}\left(1-\frac{iK}{2}\right).
\]
Ramos Oliv\'e~\cite[Theorem~2]{RamosOlive2025} generalized this bound
by allowing the curvature to fall below $K$ and accounting for the
total deficit
$\sum_{xy\in E(G)}\max\{0,K-\kappa_G(x,y)\}$.
A $d$-regular graph of order $n$ is \emph{amply regular} with
parameters $(n,d,\lambda,\mu)$ if pairs of vertices at distance one
and two have $\lambda$ and $\mu$ common neighbors, respectively.
For $\mu\ge\max\{2,\lambda\}$, Chen, Hu, Liu, and Zhang~\cite{CHLZ2026}
used a distance estimate of Lin, Lu, and Yau to bound the sizes of
successive distance spheres in such graphs. The resulting bound on
the order is sharp for hypercubes. Chen and Liu~\cite{ChenLiu2026}
used long-scale Ollivier Ricci curvature to obtain sharp diameter bounds
for distance-regular graphs and to improve the diameter bounds for
amply regular graphs.

Gamlath, Liu, Lu, and Yuan~\cite{GLLY2025} proved that $n\le 2^{2/K}$ for connected graphs
with curvature at least $K>0$ and no cycles of length three or five.
You~\cite{You2026} removed the restriction on $5$-cycles, proving
their conjecture. In both results equality characterizes hypercubes.

The bound in Theorem~\ref{thm:order} depends on $k$ and $s$ and
also applies when $K_0<K_0+s/d\le0$.
For the $3$-cube, $d=3$ and $k=4$. The formula of Ollivier and
Villani~\cite{OllivierVillani2012} gives Ollivier curvature $1/2$
at idleness $1/4$. By Bourne et al.~\cite[Theorem~5.3]{Bourne2018},
the Lin--Lu--Yau curvature is $(1/2)/(1-1/4)=2/3$, so $s=2$.
The estimate of Lin, Lu, and Yau gives $n\le16$,
Theorem~\ref{thm:order} gives $n\le11$, and the estimates of
Chen et al.\ and You both give the exact bound $n\le8$.
For the complement of the Petersen graph, $d=6$, $k=3$ and
$s=1$ by Theorem~\ref{thm:unit}, so the curvature is $5/6$.
Here the estimate of Lin, Lu, and Yau gives $n\le28$, whereas
Theorem~\ref{thm:order} gives the exact bound $n\le10$.

Bonini et al.~\cite[Theorem~1.2 and Remark~1.3]{Bonini2020} proved
a matching formula for strongly regular graphs and observed that
it holds for all regular graphs of diameter two. Chen, Liu, and
Zhang~\cite{CLZ} used local perfect matchings to determine the
curvature of conference graphs.
For an edge $xy$ of $G$, let $r(x,y)$ be the number of common
neighbors of $x,y$ in $H$, and let $\nu(x,y)$ be the number of
vertices left unmatched on either side of a maximum matching
between the exclusive neighborhoods of $x,y$ in $G$.
When $\diam(G)=2$, the formula reads
$d(\kappa_G(x,y)-K_0)=r(x,y)-\nu(x,y)$.
In Theorem~\ref{thm:base} the two counts are equal.
For Theorem~\ref{thm:unit}, we first prove that their difference
is one even when $n=2k$, where the diameter is not known in advance.
If a perfect matching fails to exist on some edge, a minimum vertex
cover at an edge maximizing $r(x,y)$ reduces the proof to $k=4$ and
$k=5$. These two cases give the two exceptional graphs.
For Theorem~\ref{thm:order}, Hehl's assignment formula gives
$d(\kappa_G(x,y)-K_0)\le r(x,y)$ for graphs of arbitrary diameter.

Section~\ref{sec:prelim} contains the preliminaries.
We prove Theorems~\ref{thm:base}, \ref{thm:unit}, and~\ref{thm:order}
in Sections~\ref{sec:base-proof}, \ref{sec:first-correction},
and~\ref{sec:order-proof}, respectively, and conclude with a few
remarks in Section~\ref{sec:examples}.

\section{Preliminaries}\label{sec:prelim}

We follow Bondy and Murty~\cite{BondyMurty} for graph terminology.
The \emph{order} of a graph $G$ is $n=|V(G)|$. For $x\in V(G)$, let
$N_G(x)$ be its \emph{open neighborhood} and $N_G[x]=N_G(x)\cup\{x\}$
its \emph{closed neighborhood}. The \emph{degree} of $x$ is
$d_G(x)=|N_G(x)|$. A graph is \emph{$d$-regular} if every vertex
has degree $d$. In a connected graph the \emph{distance} $d_G(x,y)$
is the length of a shortest path from $x$ to $y$, and the
\emph{diameter} $\diam(G)$ is the maximum distance. The largest size
of an \emph{independent set}, a set of pairwise nonadjacent vertices,
is $\alpha(G)$.

We write $K_m$ and $C_m$ for the \emph{complete graph} and the
\emph{cycle} on $m$ vertices, respectively. In a \emph{complete
multipartite graph} the vertices are partitioned into independent
sets, with all edges between distinct parts.

The \emph{complement} $\overline G$ has vertex set $V(G)$; two
distinct vertices are adjacent in $\overline G$ exactly when they are
nonadjacent in $G$. Thus $\overline K_m$ is the \emph{edgeless graph}
on $m$ vertices. The \emph{join} of vertex-disjoint graphs is obtained
from their disjoint union by adding every edge between distinct
factors. For graphs $G_1$ and $G_2$, the \emph{lexicographic product}
$G_1[G_2]$ is obtained by replacing each vertex of $G_1$ with a copy
of $G_2$ and adding all edges between copies corresponding to
adjacent vertices of $G_1$.

Write $G[S]$ for the \emph{subgraph induced by} $S\subseteq V(G)$
and $G[A,B]$ for the \emph{bipartite subgraph} consisting of disjoint
sets $A,B$ and all edges of $G$ between them. Write $e(G)$ for
the number of edges of $G$. A \emph{matching} is a set
of edges with pairwise disjoint end-vertices. The size of a
\emph{maximum matching} is the \emph{matching number}. A matching
is \emph{perfect} if it meets every vertex. A \emph{vertex cover}
is a set of vertices meeting every edge.

Let $G$ be a connected graph of order at least two. The
\emph{Wasserstein distance} between probability measures $\rho$
and $\sigma$ on $V(G)$ is
\[
 W_1(\rho,\sigma)=\min_{\pi}\sum_{u,v\in V(G)}d_G(u,v)\pi(u,v),
\]
where the minimum is over all nonnegative matrices $\pi$ with row sums
$\rho$ and column sums $\sigma$. For $0\le p<1$, the \emph{random walk
measure of idleness $p$} at $x$, denoted by $m_x^p$, assigns mass $p$
to $x$ and mass $(1-p)/d_G(x)$ to each neighbor of $x$.

\begin{definition}[Ollivier curvature and Lin--Lu--Yau curvature]
\label{def:curvature}
For distinct vertices $x,y$, the \textit{$p$-Ollivier curvature} is
\[
 \kappa_G^p(x,y)=1-
 \frac{W_1(m_x^p,m_y^p)}{d_G(x,y)}.
\]
The \textit{Lin--Lu--Yau curvature} is
\begin{equation}\label{eq:lly-definition}
 \kappa_G(x,y)=\lim_{p\to1^-}
 \frac{\kappa_G^p(x,y)}{1-p}.
\end{equation}
\end{definition}

The limit in \eqref{eq:lly-definition} exists~\cite{LinLuYau2011,Bourne2018}.
Mijailovic and Petrache~\cite{MP2026} used weighted matchings to
study Lin--Lu--Yau curvature at pairs of vertices at arbitrary distance.
For adjacent vertices of equal degree, we use Hehl's assignment formula.

\begin{theorem}[Hehl {\cite[Theorem~1.1]{Hehl2026}}]
\label{thm:hehl-assignment}
Let $G$ be a connected graph and let $xy\in E(G)$ satisfy
$d_G(x)=d_G(y)=d\ge1$. For
\[
 A_{xy}=N_G(x)\setminus N_G[y],\qquad
 B_{xy}=N_G(y)\setminus N_G[x],
\]
we have $|A_{xy}|=|B_{xy}|$ and
\begin{equation}\label{eq:hehl-formula}
 \kappa_G(x,y)=\frac1d
 \left(d+1-
 \min_{\substack{\phi:A_{xy}\to B_{xy}\\\phi\ \text{bijective}}}
 \sum_{a\in A_{xy}}d_G(a,\phi(a))\right).
\end{equation}
If $A_{xy}=B_{xy}=\varnothing$, the empty bijection has cost zero.
\end{theorem}

We call $A_{xy}$ and $B_{xy}$ the \emph{exclusive neighborhoods}
of $x$ and $y$, respectively. Suppose now that $G$ is $d$-regular.
For each $xy\in E(G)$, let
$C_{xy}=N_H(x)\cap N_H(y)$ and $r(x,y)=|C_{xy}|$. Since $x$ and $y$
are nonadjacent in $H$,
\[
 A_{xy}=N_H(y)\setminus C_{xy},\qquad
 B_{xy}=N_H(x)\setminus C_{xy}.
\]
Both sets have size $k-r(x,y)$. Write $M(x,y)$ for the matching
number of $G[A_{xy},B_{xy}]$ and let
\begin{equation}\label{eq:defect-matching}
 \nu(x,y)=k-r(x,y)-M(x,y).
\end{equation}
Thus $\nu(x,y)$ counts the unmatched vertices in either part of a
maximum matching. Equivalently, it is the minimum number of nonedges
of $G$ in a bijection from $A_{xy}$ to $B_{xy}$: the edges in any
bijection form a matching, and every maximum matching extends to
a bijection by pairing the unmatched vertices.
If $G$ is connected and $\nu(x,y)=0$, then \eqref{eq:hehl-formula}
gives $\kappa_G(x,y)=(2+|N_G(x)\cap N_G(y)|)/d$ for any diameter,
recovering the matching formula of Smith~\cite[Theorem~6.3]{Smith2014}.

\begin{lemma}\label{lem:diameter}
If $k\ge1$ and $n>2k$, then $G$ is connected and $\diam(G)=2$.
\end{lemma}
\begin{proof}
Any two closed neighborhoods intersect, since both have size
$n-k>n/2$. As $k\ge1$, $G$ is not complete.
\end{proof}

We express the matching formula of Bonini et al.~\cite[Theorem~1.2
and Remark~1.3]{Bonini2020} in terms of $r(x,y)$ and $\nu(x,y)$.

\begin{proposition}\label{prop:formula}
Let $G$ be a $d$-regular graph of order $n$ and diameter two.
Then for every $xy\in E(G)$,
\begin{equation}\label{eq:main-formula}
 \kappa_G(x,y)=K_0+\frac{r(x,y)-\nu(x,y)}d.
\end{equation}
\end{proposition}

\begin{proof}
Since $\diam(G)=2$, the cost of a bijection equals the size of
either part plus the number of nonedges used. Its minimum is
$k-r(x,y)+\nu(x,y)$. Now apply \eqref{eq:hehl-formula}.
\end{proof}

We record a consequence of K\H{o}nig's theorem that will also be
used in Sections~\ref{sec:base-proof} and~\ref{sec:first-correction}.
Suppose that $\nu(x,y)>0$ for some $xy\in E(G)$, and write
$R=\max_{uv\in E(G)}r(u,v)$. By K\H{o}nig's theorem~\cite{Konig1931}
and \eqref{eq:defect-matching}, a minimum vertex cover of
$G[A_{xy},B_{xy}]$ has size $k-r(x,y)-\nu(x,y)$. Let $A_0$ and $B_0$
be the vertices of $A_{xy}$ and $B_{xy}$, respectively, outside this
cover. Every pair in $A_0\times B_0$ is an edge of $H$, and
\begin{equation}\label{eq:uncovered}
 |A_0|+|B_0|=k-r(x,y)+\nu(x,y),\qquad
 \nu(x,y)\le |A_0|,|B_0|\le R.
\end{equation}
Indeed, the sum and the lower bounds follow by subtracting the size
of the cover from the total size of the two parts and from the size
of each part, respectively. In particular, both sets are nonempty.
For $a\in A_0$ we have $xa\in E(G)$ and
$B_0\subseteq N_H(x)\cap N_H(a)$, so $|B_0|\le r(x,a)\le R$.
Interchanging the parts gives $|A_0|\le R$.

\begin{corollary}\label{cor:constant-criterion}
Let $G$ be a $d$-regular graph of order $n$ and diameter two.
Then $G$ has constant curvature if and only if $r-\nu$ is
constant on $E(G)$. In that case, the constant $s=r-\nu$ is a
nonnegative integer and
\[
 \kappa_G\equiv K_0+s/d.
\]
The curvature is positive precisely when $n-2k+s>0$.
\end{corollary}
\begin{proof}
By Proposition~\ref{prop:formula}, only $s\ge0$ needs proof.
Choose an edge $xy$ with $r(x,y)=R$. If $s<0$, then
$\nu(x,y)=R-s>R$, contrary to \eqref{eq:uncovered}.
\end{proof}

\section{Proof of Theorem~\ref{thm:base}}\label{sec:base-proof}

\begin{lemma}\label{lem:base-zero}
If $k\ge3$ and $r=\nu$ on $E(G)$, then $r=0$ on $E(G)$.
\end{lemma}
\begin{proof}
Suppose $R=\max_{xy\in E(G)}r(x,y)>0$ and choose $xy$ attaining $R$.
By \eqref{eq:uncovered} and \eqref{eq:defect-matching},
\[
 k=|A_0|+|B_0|\le 2R\le k.
\]
Thus $k=2R$, and $M(u,v)=0$ whenever $r(u,v)=R$.
Write $A=A_{xy}$, $B=B_{xy}$ and $C=C_{xy}$. All three sets
have size $R\ge2$, and $A,B$ are completely joined in $H$.
Any two vertices of $A$ share the $R+1$ neighbors in $\{y\}\cup B$,
so $A$ is a clique in $H$. For every $a\in A$ we have $xa\in E(G)$
and $N_H(x)\cap N_H(a)=B$ by maximality. Thus no edge of $H$
joins $A$ to $C$. But $A\setminus\{a\}$ and $C$ lie in opposite
exclusive neighborhoods at $xa$, so $M(x,a)>0$, a contradiction.
\end{proof}

\begin{figure}[htbp]
\centering
\resizebox{\GraphFigureWidth}{!}{%
\begin{tikzpicture}[scale=1]
  \begin{scope}[shift={(-5.7,0)}]
    \foreach \i in {1,2,3}{\node[vertex] (t\i) at ({90+120*(\i-1)}:1) {};}
    \draw[Hedge] (t1)--(t2)--(t3)--(t1);
    \node at (0,-1.55) {$K_3$: allowed};
  \end{scope}
  \begin{scope}[shift={(-1.8,0)}]
    \foreach \i in {1,2,3,4}{\node[vertex] (q\i) at ({45+90*(\i-1)}:1) {};}
    \draw[Hedge] (q1)--(q2)--(q3)--(q4)--(q1);
    \draw[Gedge] (q1)--(q3);
    \node at (0,-1.55) {$C_4$: excluded};
    \node at (0,1.55) {opposite vertices};
  \end{scope}
  \begin{scope}[shift={(2.2,0)}]
    \foreach \i in {1,...,5}{\node[vertex] (p\i) at ({90+72*(\i-1)}:1) {};}
    \draw[Hedge] (p1)--(p2)--(p3)--(p4)--(p5)--(p1);
    \draw[Gedge] (p1)--(p3);
    \node at (0,-1.55) {$C_5$: allowed};
  \end{scope}
  \begin{scope}[shift={(6.4,0)}]
    \foreach \i in {1,...,6}{\node[vertex] (s\i) at ({90+60*(\i-1)}:1) {};}
    \draw[Hedge] (s1)--(s2)--(s3)--(s4)--(s5)--(s6)--(s1);
    \draw[Gedge] (s1)--(s3);
    \node at (0,-1.55) {$C_m$, $m\ge6$: excluded};
  \end{scope}
\end{tikzpicture}}
\caption{Cycle components of $H$ when $k=2$. Solid lines are edges
of $H$; dashed lines indicate the edges of $G$ considered in the
proof. The $6$-cycle illustrates the case of cycles of length at
least six.}
\label{fig:k2-cycles}
\end{figure}
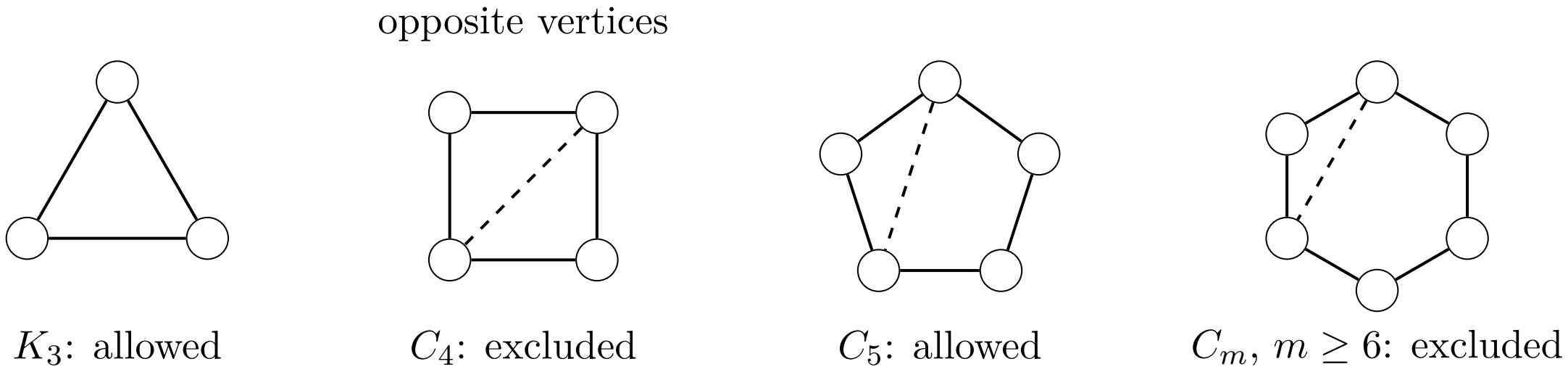

For $k=2$, the complement is a disjoint union of cycles.
Figure~\ref{fig:k2-cycles} illustrates the possibilities considered
in the following proof.

\begin{proof}[Proof of Theorem~\ref{thm:base}]
Suppose $\kappa_G\equiv K_0>0$. Then $n>2k$.
If $k=0$, then $G=K_n$. Otherwise, Lemma~\ref{lem:diameter}
and Proposition~\ref{prop:formula} give $r=\nu$ on every edge.

If $k=2$, every component of $H$ is a cycle. In a component
$v_0v_1\cdots v_{m-1}v_0$ of length $m\ge4$, consider the edge
$v_0v_2$ of $G$. For $m=4$, the two vertices have identical
neighborhoods in $H$, so $r=2$ and $\nu=0$. For $m\ge6$ we have
$r=1$, but the exclusive neighborhoods are $\{v_3\}$ and
$\{v_{m-1}\}$, whose vertices are adjacent in $G$, so again $\nu=0$.
Hence only triangles and $5$-cycles occur. Taking complements gives
\textup{(i)}, since $\overline{C_5}\cong C_5$.

If $k=1$, then $H$ is a perfect matching. If $k\ge3$,
Lemma~\ref{lem:base-zero} shows that any two vertices with a common
neighbor in $H$ are adjacent in $H$. In either case every component
of $H$ is a clique of order $k+1=n-d$, giving \textup{(ii)}.

Conversely, in both families $n>2k$: in \textup{(i)} we have
$n\ge5$ and $k=2$, and in \textup{(ii)} there are at least two
parts of size $k+1$. If the end-vertices of an edge $xy$ of $G$
lie in different components of $H$, then $r=0$ and all edges
between the exclusive neighborhoods are present in $G$, so $\nu=0$.
Otherwise $x,y$ lie on a $5$-cycle of $H$. They have one common
neighbor there, and the two remaining vertices of the cycle form
the two singleton exclusive neighborhoods and are adjacent in $H$.
Thus $r=\nu=1$. In both cases the minimum cost is $k-r+\nu=k$
by Lemma~\ref{lem:diameter} when $k\ge1$ and directly when $k=0$.
Hence \eqref{eq:hehl-formula} gives $\kappa_G\equiv K_0>0$.
\end{proof}

\section{Proof of Theorem~\ref{thm:unit}}\label{sec:first-correction}

Throughout this section, $G$ is a connected $d$-regular graph of
order $n\ge2$ and $H=\overline G$. By \eqref{eq:hehl-formula},
the condition $\kappa_G\equiv K_0+1/d>0$ is equivalent to
$n\ge2k$ and minimum assignment cost $k-1$ on every edge.
For $k=0$ this cost is negative. For $k=1$ the complement is a
perfect matching and the cost is one. For $k=2$, cost one requires
$r=1$ on every edge of $G$. Thus $H$ is a cycle in which every
two nonadjacent vertices have exactly one common neighbor, so
$H=C_5$. But then the unique pair to be matched at each edge of $G$
is at distance two. We may therefore assume $k\ge3$.

\subsection{The matching identity and the strongly regular case}

\begin{lemma}\label{lem:match}
Suppose that $\kappa_G\equiv K_0+1/d>0$. Then for every $xy\in E(G)$,
writing $r=r(x,y)$ and $\nu=\nu(x,y)$, we have
\begin{equation}\label{eq:match}
 r=1+\nu,\qquad M(x,y)=k-2r+1,\qquad 1\le r\le(k+1)/2.
\end{equation}
In particular, $H$ has diameter two.
\end{lemma}
\begin{proof}
It suffices to prove $r=1+\nu$, since the remaining assertions
follow from \eqref{eq:defect-matching} and $r\ge1$. For $n>2k$
this follows from Lemma~\ref{lem:diameter} and
Proposition~\ref{prop:formula}. Suppose $n=2k$. Closed neighborhoods
in $G$ have size $k$, so two vertices at distance at least three
have complementary closed neighborhoods. Connectivity gives an
edge between these two sets, so the distance is exactly three.
Distinct vertices cannot have the same
closed neighborhood, since the assignment cost on their edge would
be zero. Thus the pairs at distance three form a matching.

Fix $xy\in E(G)$. The minimum cost $k-1$ is at least $k-r+\nu$.
Equality holds if a maximum matching in $G[A_{xy},B_{xy}]$ extends
to a bijection pairing the unmatched vertices at distance two.
This is clear for $\nu=0$. For $\nu\ge2$, extend the forbidden
pairs at distance three among the unmatched vertices to a bijection
and cyclically shift its images. The resulting bijection avoids
all forbidden pairs, and maximality of the matching excludes
distance one.

It remains to rule out $\nu=1$ when every maximum matching leaves
a pair at distance three. Such a matching gives cost $k-r+2$,
and a bijection using fewer edges of $G$ has at least two nonedges.
Thus $k-r+2=k-1$, so $r=3$ and $k\ge4$.
Let $a\in A_{xy}$ and $b\in B_{xy}$ be the two unmatched vertices.
Both are isolated in $G[A_{xy},B_{xy}]$: replacing a
matched edge by one incident with $b$, for example, would leave
$a$ opposite a vertex other than $b$ and hence at distance two.

Since $n=2k$, we have $|N_G(x)\cap N_G(y)|=r-2=1$. Let $t$ be
this common neighbor. As $N_G[a]$ and $N_G[b]$ partition $V(G)$,
we may assume $ta\in E(G)$. All vertices of $A_{xy}\setminus\{a\}$
are adjacent to $a$ in $G$, since none is adjacent to $b$. Hence
$N_G[x]\setminus N_G[a]=\{y\}$. The assignment at $xa$ has just
one pair and costs at most three. Thus $k-1\le3$, forcing $k=4$.
But then $d=3$ and $N_G[x]=N_G[t]=\{x,y,a,t\}$, a contradiction.
\end{proof}

\begin{proposition}\label{prop:zero}
Let $G$ be a connected $d$-regular graph of order $n$ with $d\ge1$
and $k=n-1-d\ge3$.
The following conditions are equivalent.
\begin{enumerate}[label=\textup{(\roman*)},leftmargin=2.5em]
\item $G$ has constant curvature $K_0+1/d$, and $G[A_{xy},B_{xy}]$
has a perfect matching for every $xy\in E(G)$.
\item $G$ is strongly regular with parameters $(n,d,2d+1-n,\mu)$
for some $\mu$.
\item $\overline G$ is strongly regular with parameters $(n,k,\lambda,1)$
for some $\lambda\ge0$.
\end{enumerate}
In this case $G$ has diameter two, $K_0+1/d>0$, and $\alpha(G)=\lambda+2$.
\end{proposition}
\begin{proof}
Assume \textup{(i)}. A perfect matching gives minimum cost
$k-r(x,y)$, so $r(x,y)=1$ on every edge of $G$. In particular,
$H$ is connected. We show that $H$ is strongly regular
(see also \cite[Section~4]{vanDamHaemers}).

Fix $w\in V(H)$. Each component of $H[N_H(w)]$ is a clique:
the end-vertices of an induced path of length two would share
both $w$ and its middle vertex. For $u,v$ in different components,
count the walks of length three from $u$ to $v$. Those starting
with $uw$ are in bijection with the other vertices in the component
of $v$. For each $z\in N_H(u)\setminus\{w\}$, the vertices $z,v$
are nonadjacent, since $w$ is the only common neighbor of $u,v$.
Thus exactly one walk starts with $uz$. Reversing the walks shows
that the components have equal order. Hence the number of common
neighbors on an edge incident with $w$ is independent of that edge.
By connectivity this number is constant on $E(H)$, proving
\textup{(iii)}. The local cliques have order $\lambda+1$, so the
largest clique in $H$ has order $\lambda+2$ and $\alpha(G)=\lambda+2$.

Conversely, assume \textup{(iii)}. Counting paths of length two from
a vertex to its nonneighbors in $H$ gives
$n-k-1=k(k-1-\lambda)>0$. Hence $\lambda\le k-2$ and
$n=1+k(k-\lambda)>2k$. Lemma~\ref{lem:diameter} gives $\diam(G)=2$.
For an edge $xy$ of $G$, the two parts have size $k-1$, since
$r(x,y)=1$. Each $a\in A_{xy}$ is adjacent in $H$ to at most one
vertex of $B_{xy}$: any such vertex is common to the nonadjacent pair $a,x$
in $H$. The same holds on the other side. Thus the edges missing from
$G[A_{xy},B_{xy}]$ form a matching. Extend this matching to a bijection
of the parts and cyclically permute its images; since $k-1\ge2$, the
new bijection uses only edges of $G$. Proposition~\ref{prop:formula}
now gives \textup{(i)}, with $K_0+1/d=(n-2k+1)/d>0$.

Finally, \textup{(ii)} and \textup{(iii)} are equivalent since
strong regularity is preserved by complementation and, for $xy\in E(G)$,
\[
 r(x,y)=n-2d+|N_G(x)\cap N_G(y)|.
\]
\end{proof}

Scapellato~\cite{Scapellato1986} classified the $2$-connected graphs
of diameter two in which each pair of vertices is joined by a unique
shortest path. One of the three classes consists of the strongly
regular graphs with $\mu=1$. For these graphs, Deutsch and
Fisher~\cite{DeutschFisher2001} obtained a lower bound on $k$ in
terms of $\lambda$.

For $3\le k\le5$, the only graph $H$ in
Proposition~\ref{prop:zero}\textup{(iii)} is the Petersen graph.
Indeed, $\lambda+1$ divides $k$ by the local clique partition,
and $\lambda\le k-2$. If $\lambda>0$, then $k=4$, $\lambda=1$
and $n=13$. Every edge of $H$ would lie in exactly one triangle,
yet $|E(H)|=26$ is not divisible by three. Hence $\lambda=0$ and
$n=k^2+1$. A $k$-regular graph of diameter two and order $k^2+1$
is called a \emph{Moore graph}. The assertion now follows from
the theorem of Hoffman and Singleton~\cite{HoffmanSingleton1960}
on Moore graphs.

\subsection{Reduction to \texorpdfstring{$k=4$ and $k=5$}{k = 4 and k = 5}}\label{sec:reduction}

For the rest of the proof of necessity, assume that
$\kappa_G\equiv K_0+1/d>0$ and
$R=\max_{xy\in E(G)}r(x,y)\ge2$. We call an unordered pair
$\{x,y\}$ with $xy\in E(G)$ and $r(x,y)=R$ a \emph{maximum pair}.
Fix such a pair, and write $A=A_{xy}$, $B=B_{xy}$ and $C=C_{xy}$.
By \eqref{eq:match} we have $\nu(x,y)=R-1>0$. Applying
\eqref{eq:uncovered} to a minimum vertex cover of $G[A,B]$, we
obtain sets $A_0\subseteq A$ and $B_0\subseteq B$ completely joined
in $H$, with
\begin{equation}\label{eq:reduction}
 |A_0|+|B_0|=k-1,\qquad R-1\le |A_0|,|B_0|\le R.
\end{equation}
Let $m=\lfloor k/2\rfloor$. The two sizes differ by at most one,
so we may assume $|B_0|=m$ and $|A_0|=k-1-m$. Combining
\eqref{eq:reduction} with $R\le(k+1)/2$, we see that either
$R=m$, or $k=2m+1$ and $R=m+1$. In the latter case, for every
maximum pair $\{u,v\}$ we have $M(u,v)=0$, that is,
\begin{equation}\label{eq:sat}
 H[A_{uv},B_{uv}]=K_{m,m}.
\end{equation}
Throughout the remainder of Section~\ref{sec:first-correction},
adjacency refers to $H$ unless otherwise specified. At a nonedge
$uv$ of $H$, the two parts under consideration are $A_{uv}$ and $B_{uv}$.

\begin{lemma}\label{lem:reduce}
If $R\ge2$, then $k=4$ or $k=5$.
\end{lemma}
\begin{proof}
For $k=3$, the assumption $R\ge2$ gives $R=2$. Write
$A=\{a\}$, $B=\{b\}$. Then $a,b$ are adjacent by \eqref{eq:sat}.
If $a$ has no neighbor in $C$, then $r(x,a)=1$, yet at $xa$
the vertex $y$ has no neighbor in $G$ in the opposite part $C$, contradicting
\eqref{eq:match}. Thus both $a,b$ have neighbors in $C$, necessarily
distinct since each vertex of $C$ is already adjacent to $x,y$.
All six vertices now have degree three. Since $H$ is connected,
$n=6$ and $G$ is a connected $2$-regular graph, hence $C_6$.
The unique pair to be matched at each edge of $C_6$ is at distance
three, contradicting the required cost $k-1=2$.

Suppose now that $k\ge6$, so $m\ge3$.

Assume first that $R=m$.
The set $A_0$ is a clique in $H$: any two of its vertices share
$\{y\}\cup B_0$, of size $m+1$. For $a\in A_0$, the common neighbors
of $x,a$ in $H$ are precisely $B_0$, so no vertex of $A_0$ is joined
in $H$ to $C$. At the edge $xa$ of $G$, we can match $A_0\setminus\{a\}$
into $C$ in $G$. If $k$ is odd we can also match $y$ to the unique
vertex of $B\setminus B_0$. Indeed, these sets lie in the respective
exclusive neighborhoods of $xa$. Thus
\[
 \begin{array}{ll}
 m-2\le M(x,a)=1 & (k=2m),\\
 m\le M(x,a)=2 & (k=2m+1).
 \end{array}
\]
The second inequality is impossible. The first gives $m=3$, so
$k=6$, $R=3$ and $B_0=B$.

Write $A_0=\{p,p'\}$. We have $|A|=|B|=|C|=3$.
In $H$, $p$ has neighbors $y,p'$, all of $B$, and one more vertex
$z\notin C$. At $xp$, the parts are $\{y,p',z\}$ and $C$.
As $p'$ is joined to all of $C$ in $G$ and $M(x,p)=1$, the vertex
$z$ is adjacent in $H$ to all of $C$. Unless $yz\in E(H)$, the pair $y,z$
shares $C\cup\{p\}$, contrary to $R=3$. Therefore $z$ is the unique
vertex of $A\setminus A_0$. The argument for $p'$ gives the same $z$.

Write $Q=\{y,z\}$. The set $A_0\cup Q$ is a clique. The other
neighbors of each vertex of $A_0$ are precisely $B$, and those
of each vertex of $Q$ are precisely $C$. Also $N_H(x)=B\cup C$.
Let $W$ be the set of vertices outside these eleven vertices.
Since $n\ge12$, we may take $w\in W$. Counting common neighbors
of $w$ with $p,y,x$ in turn shows that $w$ has a neighbor in each
of $B,C$ and at most three in their union.

Suppose $w$ has two neighbors in $B$ and one in $C$. At $pw$, one
part consists of $p'$, the two vertices of $Q$ and the remaining
vertex of $B$; the other consists of one vertex of $C$ and three
of $W$. In $G$, match the vertex of $B$ first: it already has
three neighbors in $H$ outside the opposite part, namely $x,p,p'$.
Match $Q$ to two remaining vertices of $W$ and $p'$ to the last
vertex. This contradicts $M(p,w)=3$. By symmetry every vertex
of $W$ has exactly one neighbor in each of $B,C$.

At $xw$ we now have $r=2$ and $\nu=1$. One part lies in $W$
and the other in $B\cup C$. By \eqref{eq:uncovered}, they contain
subsets completely joined in $H$ whose sizes sum to five and are
at most three each. As each vertex of $W$ has only two neighbors
in $B\cup C$, three vertices of $W$ share a neighbor in $B$ and
one in $C$. These two neighbors have degree six already: they are
adjacent to $x$, the three vertices of $W$ and the corresponding
pair $A_0$ or $Q$. They are therefore nonadjacent but have four
common neighbors, contrary to $R=3$.

It remains to consider $k=2m+1$ and $R=m+1$.
Here $A=A_0$, $B=B_0$ and \eqref{eq:sat} applies.

Suppose first that $A$ is a clique in $H$. Each $a\in A$ has just
one neighbor $z_a$ in $H$ besides $y$, $B$ and $A\setminus\{a\}$.
If $z_a\in C$, then $r(x,a)=m+1$ and $M(x,a)=0$. But any other
$a'\in A$ has at most one neighbor in $C$ in $H$, so it has a neighbor
in $C\setminus\{z_a\}$ in $G$, a contradiction. Thus $H[A,C]$ is empty.
Now $M(x,a)=2$, yet $A\setminus\{a\}$ can be matched into $C$ in $G$.
Hence $m=3$. If $z_a$ has a neighbor in $C$ in $G$, we can add that
pair by matching the two other vertices of $A$ into the rest of $C$.
Thus $C\subseteq N_H(z_a)$. Since $z_a\notin A\cup C=N_H(y)$,
we get $r(y,z_a)\ge |C|+1$ by counting $a$ as well, a contradiction.

Otherwise take nonadjacent $a,a'\in A$ in $H$. Their common neighbors
are exactly $\{y\}\cup B$. Put $D_u=N_H(u)\setminus(\{y\}\cup B)$ for
$u\in A$. Then $D_a,D_{a'}$ are disjoint $m$-sets completely joined in
$H$. Any neighbor $w$ of $a$ in $H[A]$ would be adjacent to every vertex of
$\{y,a\}\cup B\cup D_{a'}$ by \eqref{eq:sat}, giving degree at least $2m+2$. Thus both $a,a'$ are
isolated in $H[A]$. Pairing $a$ with each other vertex shows that
$A$ is independent in $H$.

All $D_u$ are therefore pairwise disjoint and completely joined across
distinct sets. Each $w\in D_u$ has at least $1+m(m-1)$ neighbors in $H$,
counting $u$ and the other sets. This exceeds $2m+1$ unless $m=3$.
For $m=3$ these are all its neighbors. No $D_u$ meets $C$, since then
a vertex there would also be adjacent to $x$. Hence $x,w$ are nonadjacent in $H$
and have no common neighbor, contrary to \eqref{eq:match}.
\end{proof}

It follows from \eqref{eq:match} that the remaining possibilities
for $(k,R)$ are $(5,2)$, $(5,3)$ and $(4,2)$.

\subsection{The case \texorpdfstring{$k=5$}{k = 5}}\label{sec:five}

We first show that the case $R=2$ gives the graph in
Theorem~\ref{thm:unit}\textup{(iii)}. We then exclude $R=3$.

\begin{figure}[htbp]\centering
\begin{tikzpicture}[scale=.87]
\foreach \i in {0,...,4}{
 \coordinate (o\i) at ({90-72*\i}:1.75);
 \begin{scope}[shift={(o\i)},rotate={-72*\i}]
 \draw[gray] (0,0) ellipse (.45 and .20);
 \coordinate (a\i) at (-.23,0); \coordinate (b\i) at (.23,0);
 \end{scope}
 \node at ({90-72*\i}:2.19) {$V_{\i}$};
}
\foreach \i/\j in {0/1,1/2,2/3,3/4,4/0}{
 \foreach \p in {a,b}{\foreach \q in {a,b}{\draw[thin] (\p\i)--(\q\j);}}}
\foreach \i in {0,...,4}{\fill (a\i) circle (2pt);\fill (b\i) circle (2pt);}
\end{tikzpicture}
\caption{The graph $C_5[\overline K_2]$. Two consecutive parts induce $K_{2,2}$.}\label{fig:blowup}
\end{figure}
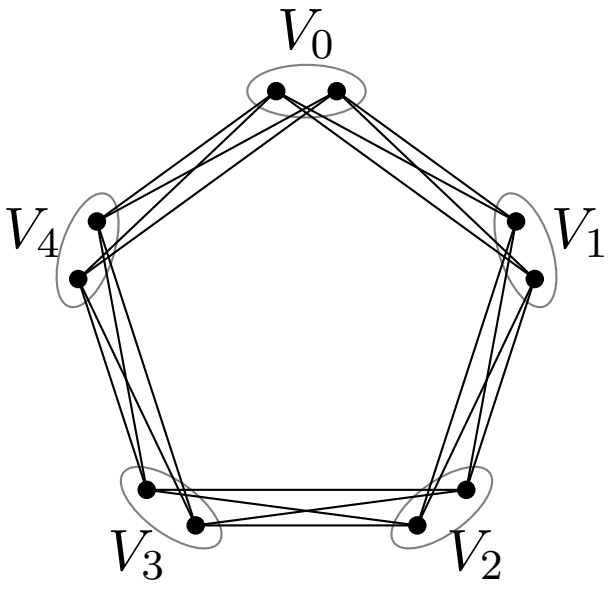

\begin{lemma}\label{lem:pentagonal}
If $k=5$ and $R=2$, then $G\cong C_5[\overline K_2]$.
Conversely, this graph has diameter two, independence number four
and constant curvature $1/4=K_0+1/d$.
\end{lemma}
\begin{proof}
By \eqref{eq:reduction}, write $A_0=\{a,a'\}$, $A=A_0\cup\{u\}$
and $B=B_0\cup\{v\}$, where $|B_0|=2$. Since $a,a'$ share
$\{y\}\cup B_0$, they are adjacent. Similarly $B_0$ spans an edge.
The fifth neighbor $z$ of $a$ besides $y,a'$ and $B_0$ lies outside
$C\cup\{v\}$, since $r(x,a)=2$. The same holds for $a'$.
At $xa$ the two parts are $\{y,a',z\}$ and $C\cup\{v\}$.
In $G$ we can match $y$ to $v$ and $a'$ to either member of $C$.
As $M(x,a)=2$, $z$ is adjacent in $H$ to both members of $C$.
It therefore shares $C\cup\{a\}$ with $y$, forcing $z=u$.
Applying this to both vertices of $A_0$ and interchanging the parts gives
\[
 N_H(u)=\{y\}\cup A_0\cup C,\qquad N_H(v)=\{x\}\cup B_0\cup C.
\]
The two vertices of $C$ share $x,y,u,v$, so they are adjacent.
All ten vertices have degree five. Since $H$ is connected, it is
$C_5[K_2]$, with consecutive pairs $A_0,B_0,\{x,v\},C,\{y,u\}$.
Taking complements gives $G\cong C_5[\overline K_2]$.

Conversely, $C_5[\overline K_2]$ is $4$-regular of order ten, and any
two nonadjacent vertices have a common neighbor. An independent
set meets at most two parts, and two nonconsecutive parts form an
independent set of size four (Figure~\ref{fig:blowup}).
For every edge $xy$, the graph $G[A_{xy},B_{xy}]$ consists of two
copies of $K_{1,2}$ with an edge joining their centers. The centers
form a vertex cover, and two disjoint pendant edges form a matching.
Thus $M(x,y)=2$, $r=5-3=2$ and $\nu=1$. Proposition~\ref{prop:formula}
gives curvature $1/4$.
\end{proof}

Assume now that $k=5$ and $R=3$. For an arbitrary maximum
pair $\{x,y\}$, write $A=\{a,a'\}$, $B=\{b,b'\}$,
$C=C_{xy}$ and $W=V(H)\setminus(\{x,y\}\cup A\cup B\cup C)$.
Thus $|C|=3$, and $A,B$ are completely joined by \eqref{eq:sat}.

\begin{lemma}\label{lem:five-adj}
If $k=5$ and $R=3$, then both exclusive neighborhoods at every maximum pair
are independent in $H$.
\end{lemma}
\begin{proof}
Suppose, by symmetry, that $aa'\in E(H)$.
Besides $y,a'$ and $B$, the vertex $a$ has one neighbor $z_a$.
If $z_a\in C$, then $r(x,a)=3$ and \eqref{eq:sat} forces
$a'$ to be adjacent to both vertices of $C\setminus\{z_a\}$.
This would give $a'$ at least six neighbors. Thus $z_a\in W$. The same argument gives $z_{a'}\in W$.
If $bb'$ is an edge, define $z_b,z_{b'}\in W$ analogously.

We claim that neither $z_a$ nor $z_{a'}$ has a neighbor in $C$.
Assume $z_a$ has a neighbor $c\in C$. Then $a,c$ share $y,z_a$.
They cannot be a maximum pair, since $a'$ and $x$ in opposite
parts are nonadjacent in $H$. Thus $r(a,c)=2$ and $c$
has no neighbor in $B$. Write $N_H(c)=\{x,y,z_a,p,q\}$. At $ac$ the parts are $\{a',b,b'\}$ and $\{x,p,q\}$. Match $a'$ to $x$ in $G$.
Since $M(a,c)=2$, the bipartite graph in $H$ between $B$ and
$\{p,q\}$ contains two edges sharing a vertex: otherwise the
matching in $G$ could be completed by matching $B$ to $\{p,q\}$.

Suppose $bb'$ is not an edge of $H$. Put
$E_i=N_H(i)\setminus(\{x\}\cup A)$ for $i=b,b'$. These two-element sets are
disjoint and completely joined, since $b,b'$ already share $x$ and $A$.
Thus the two incident edges have their common end-vertex in $B$,
and we may assume $E_b=\{p,q\}$. Now $b,c$ share $x,p,q$.
By \eqref{eq:sat}, $A\subseteq N_H(z_a)$, so $z_a=z_{a'}=:z$.
As $y,z$ share $A$ and $c$, each of the two remaining neighbors of $z$
is adjacent to both vertices of $C\setminus\{c\}$ by \eqref{eq:sat}.
Moreover, $p,q$ share $b,c$ and $E_{b'}$,
so $pq$ is an edge. This accounts for all five neighbors of each
of $p,q$. Neither is adjacent to $x$, so $E_b\cap C=\varnothing$.

The vertex $z$ has no neighbor in $B$: $E_b=\{p,q\}$,
and membership in $E_{b'}$ would give $z$ six neighbors
$A\cup\{b',c,p,q\}$.
Take a remaining neighbor $v$ of $z$ outside $A\cup\{c\}$.
Then $v\in W$ and $v$ has no neighbor in $\{x\}\cup A$.
Neither $p$ nor $q$ is adjacent to $z$, by the degree count above.
Hence $v\notin E_b$, and $d_H(v,b)\le2$ forces $v$ to be adjacent
to $p$ or $q$. Thus $v\in E_{b'}$, since
$N_H(p)\cup N_H(q)=\{b,c,p,q\}\cup E_{b'}$.
But then $v$ has six neighbors, namely $b',p,q,z$ and both
vertices of $C\setminus\{c\}$.

If $bb'$ is an edge, each of $b,b'$ has only one neighbor outside
$\{x\}\cup A\cup B$. The two edges sharing a vertex therefore
give $z_b=z_{b'}=:v\in\{p,q\}$. Since $vc\in E(H)$, interchanging
sides also gives $z_a=z_{a'}=:u$. The vertices $u,v$ are distinct since $u=z_a$ and $v\in\{p,q\}$.
We have $N_H(u)\cap C=N_H(v)\cap C=\{c\}$ by the bound on $r(y,u)$ and
$r(x,v)$. By \eqref{eq:sat} the two remaining neighbors of each of
$u,v$ are adjacent to both vertices of $C\setminus\{c\}$. In
particular, $u,v$ are nonadjacent. The two vertices of
$C\setminus\{c\}$ now have at least four common neighbors, including
$x,y$, so they must be adjacent. As their degree is five, the two
remaining neighbors of $u$ and those of $v$ form the same set
$T\subseteq W\setminus\{u,v\}$. There are no further vertices
in $W$, since any such vertex would have no common neighbor with
$a$. Hence $n=2+2+2+3+4=13$, which is impossible for a $5$-regular
graph. This proves the claim.

As $d_H(x,z_a)=d_H(x,z_{a'})=2$, both $z_a$ and $z_{a'}$ have
a neighbor in $B$. If $B$ is independent, use the disjoint, completely joined
sets $E_b,E_{b'}$ as above. Say $z_a\in E_b$. Then $z_a,b'$ share
$a$ and $E_{b'}$. Their two parts must be completely joined.
One is $\{x,a'\}$, yet $N_H(x)\cap N_H(a')=B$, which contains $b'$
itself and cannot contain the two members of the opposite side.
This contradiction shows that $bb'$ is an edge.

By the preceding argument with the parts interchanged, the extra
neighbors of $b,b'$ also have no neighbors in $C$. Therefore $\{z_a,z_{a'}\}=\{z_b,z_{b'}\}$.
If this is a singleton $\{z\}$, then $A\cup B\subseteq N_H(z)$. Since $H$ has diameter
two and $H[A\cup B,C]$ has no edges, the fifth neighbor $w$ of
$z$ is adjacent to every vertex of $C$.
Now $x,w$ share $C$. By \eqref{eq:sat}, the two neighbors of
$w$ outside $C$ must both be adjacent to $b,b'$. Yet
$N_H(b)\cap N_H(b')=\{x,z\}\cup A$, and $w$ is adjacent to
neither $x$ nor any member of $A$, a contradiction.

Otherwise write $A=\{a_1,a_2\}$ and $B=\{b_1,b_2\}$, with common
extra neighbor $z_i$ of $a_i,b_i$. The vertices $z_1,z_2$ are
nonadjacent: otherwise $a_2,z_1$ would share $a_1,b_1,z_2$, and
\eqref{eq:sat} would join $y$ to the two remaining neighbors of
$z_1$ in $W$. Hence $r(a_2,z_1)=2$. The parts are
$\{y,b_2,z_2\}$ and the three remaining neighbors $T$ of $z_1$
in $W$. Both $y$ and $b_2$ are adjacent in $G$ to every vertex of
$T$. Since $M(a_2,z_1)=2$, we must have $T\subseteq N_H(z_2)$.
Every vertex of $W$ is at distance at most two from $a_1$, so
$W=\{z_1,z_2\}\cup T$.

Each $t\in T$ has a neighbor in $C$, as $d_H(x,t)=2$. It cannot
be adjacent to all three vertices, since \eqref{eq:sat} would join both $z_i$ to all of $B$.
If $t$ has exactly two neighbors in $C$, the parts at $xt$ are $B$ together
with the remaining vertex of $C$, and $z_1,z_2$ together with a
vertex of $T$. In $G$, match the vertex of $T$ to $b_1$, then $z_1$ to $b_2$ and $z_2$ to
the remaining vertex of $C$. This contradicts $M(x,t)=2$.
Thus each $t$ has exactly one neighbor in $C$. Each vertex of $C$
has a neighbor in $T$ since it is at distance two from $z_1$.
Hence the edges between $T$ and $C$ form a perfect matching.
Degree five now forces both $T$ and $C$ to be cliques. For a
nonedge $tc$ with $t\in T$ and $c\in C$, the common neighbors
are their two partners. The parts consist of $z_1,z_2$ and the
third vertex of $T$, and $x,y$ and the third vertex of $C$. Matching
the third vertex of $T$ to $x$ and $z_1,z_2$ to the other two vertices
gives a perfect matching in $G$, again impossible.
\end{proof}

\begin{lemma}\label{lem:five-dir}
If $k=5$, then $R\ne3$.
\end{lemma}
\begin{proof}
Suppose otherwise. By Lemma~\ref{lem:five-adj}, both parts
at every maximum pair are independent.
For such a pair $x,y$, put $D_a=N_H(a)\setminus(\{y\}\cup B)$ and
define $D_{a'}$ similarly. These two-element sets are disjoint and completely
joined, by applying \eqref{eq:sat} to $a,a'$. We show that at most
one edge joins $C$ to $A\cup B$.

Suppose $ac\in E(H)$ for some $c\in C$. Since $x,a$ share $B$,
$a$ cannot be adjacent to any other
member of $C$, and $D_a=\{c,w\}$ with $w\in W$. The vertex $c$ has
all five neighbors $x,y,a$ and $D_{a'}$. Thus $c,w$ are nonadjacent
and share $a$ and $D_{a'}$. By \eqref{eq:sat} the two remaining
neighbors of $w$ are common neighbors of $x,y$, so they form
$C\setminus\{c\}$. In particular, $D_{a'}\cap C=\varnothing$ and
$N_H(w)\cap B=\varnothing$. If $b$ has a neighbor $c'\in C$, then
$c'\ne c$. By symmetry, the neighbors of $c'$ are $x,y,b$ and
the two vertices of $N_H(b')\setminus(\{x\}\cup A)$. As $wc'\in E(H)$,
this implies $wb'\in E(H)$, a contradiction.

Form a graph whose vertices are the maximum pairs. For each
$\{x,y\}$ join $A$ to $B$. Indeed, $A,B$ are nonadjacent pairs
in $H$ with common neighborhoods $\{y\}\cup B$ and $\{x\}\cup A$,
respectively. Hence both are maximum pairs, and the edge $AB$
determines $\{x,y\}$ uniquely by these same identities. The graph
therefore has as many edges as vertices.

Every neighbor of $A$ in this graph is a maximum pair contained
in $\{y\}\cup B$, since the corresponding parts are completely
joined in $H$. Besides $B$, the only possibilities are pairs
$\{y,b\}$ with $b\in B$. As $r(y,b)=2+|N_H(b)\cap C|$, the
degrees of $A$ and $B$ are at most
edge joins $C$ to $A\cup B$, the maximum degree is
at most two and every edge has an end-vertex of degree one.
This contradicts the average degree of two.
\end{proof}

\subsection{The case \texorpdfstring{$k=4$}{k = 4}: excluding triangles}\label{sec:four}

We have $R=2$. For any nonedge $xy$ of $H$ with $r(x,y)=2$,
the two parts have size two and $M(x,y)=1$. Consequently,
\begin{equation}\label{eq:star}
 \text{$H[A_{xy},B_{xy}]$ contains two incident edges but not all four edges.}
\end{equation}
Indeed, one must block both perfect matchings of $K_{2,2}$ in $G$
but leave at least one edge. We use this observation to exclude
triangles in $H$.

\begin{lemma}\label{lem:twins}
If $k=4$ and $R=2$, then no two vertices of $H$ have the same
closed neighborhood, and $H$ contains no $K_4$.
\end{lemma}
\begin{proof}
Suppose first that $N_H[p]=N_H[q]$ in $H$ for distinct vertices $p,q$.
Write $L=N_H(p)\setminus\{q\}$. The three vertices in $L$ cannot
induce a two-edge path, since its end-vertices would share three
neighbors. Nor can they form a triangle, since this would give
a component $K_5$. For $i\in L$ put $D_i=N_H(i)\setminus N_H[p]$.
These sets cover the vertices outside $N_H[p]$ by diameter two.

If $L$ is independent, the $D_i$ are disjoint two-element sets because the
vertices of $L$ already share $p,q$. Each $H[D_i,D_j]$, $i\ne j$,
has minimum degree at least one: every vertex of $D_i$ must reach
$j$ in two steps through $D_j$, and conversely.
By \eqref{eq:star}, it therefore has three edges. The nine edges
between the three sets use all residual degrees. Thus the two vertices
of $D_i$ are nonadjacent and share $i$ and a vertex in each of the
other sets, impossible.

Otherwise let $rs$ be the only edge in $L$, with $t$ the third vertex.
Write $D_r=\{a\}$, $D_s=\{a'\}$ and $D_t=\{b,c\}$. Neither $a$ nor $a'$
belongs to $D_t$, since $r,t$ and $s,t$ already share $p,q$.
At $r,t$ the parts are $\{s,a\}$ and $\{b,c\}$, so
\eqref{eq:star} forces $a$ to be adjacent to both $b$ and $c$.
The same holds for $a'$.
If $a=a'$, the nonedge $a,t$ has parts $\{r,s\}$ and
$\{p,q\}$ completely joined, impossible. Otherwise $b,c$ share
$t,a,a'$ and must be adjacent. The only vertices still of degree
less than four are $a,a'$, so they are adjacent as well. At $r,a'$ the parts $\{p,q\}$ and
$\{b,c\}$ have no edges between them, again impossible.

Now suppose $H$ contains a $K_4$. Its four vertices have distinct
additional neighbors, since two clique vertices with the same
additional neighbor would have identical closed neighborhoods.
A vertex outside these eight would have to be adjacent to all four
additional neighbors, since
it is at distance two from each vertex of the clique.
Two such vertices would have four common neighbors and no degree
left to be adjacent, so there is at most one. Each additional neighbor
is therefore adjacent to at least two of the others. Take an edge $u'v'$
between two additional neighbors, say of $u,v$ in the clique. At $u,v'$
the common neighbors are $v,u'$. Each remaining clique vertex has
only one neighbor outside, and these neighbors are distinct, violating
\eqref{eq:star}.
\end{proof}

\begin{lemma}\label{lem:diamonds}
If $k=4$ and $R=2$, then no edge of $H$ belongs to two triangles.
\end{lemma}
\begin{proof}
Suppose an edge $pq$ lies in two triangles with third vertices $r,s$.
By Lemma~\ref{lem:twins}, $r,s$ are nonadjacent. Write
\[
 N_H(r)=\{p,q,u,w\},\qquad N_H(s)=\{p,q,v,v'\}.
\]
The four vertices $u,w,v,v'$ are distinct, and by \eqref{eq:star}
we may assume $uv,uv'\in E(H)$. Neither $p$ nor $q$ is adjacent
to $u$, since otherwise $s,u$ would have three common neighbors.
We claim that there are no edges between $\{p,q\}$ and $\{v,v'\}$.
Indeed, if $pv\in E(H)$, then $qv\notin E(H)$
since $r,v$ already share $u,p$. Write $N_H(v)=\{s,u,p,f\}$.
At $r,v$ the parts $\{q,w\}$ and $\{s,f\}$ must contain two incident
edges across them. Since $ws\notin E(H)$, this forces $qf\in E(H)$. But then
$q,v$ share $p,s,f$. This argument applies to any two incident edges
across $\{u,w\},\{v,v'\}$: none of the three vertices is adjacent to $p$ or $q$.

Suppose that $w$ is adjacent to one of $p,q$, say $p$. Then $w$
has no neighbor in $J=\{v,v'\}$ by the preceding observation. Write $N_H(q)=\{p,r,s,Q\}$ and $N_H(w)=\{p,r\}\cup K$,
where $|K|=2$. Here $Q\ne w$ since equal closed neighborhoods are
excluded. As $q,w$ share $p,r$, we have $Q\notin K$ and
\eqref{eq:star} forces $K\subseteq N_H(Q)$, since $s$ has no neighbor
in $K$. In particular $u\notin K$, as otherwise $u$ would have
the five neighbors $r,v,v',w,Q$.

The edges between $J$ and $K$ form a perfect matching. Indeed, the
distances from $s$ to $K$ and from $w$ to $J$ give minimum degree
one across these sets. Three or more edges would give $v,v'$ a third
common neighbor besides $s,u$, forcing them to be adjacent even though
one already has degree four. Moreover, $u$ has no neighbor in $K$:
if $D\in N_H(u)\cap K$,
the parts at $u,w$ are $J$ and $\{p\}\cup(K\setminus\{D\})$, with
only one edge between them. If $Q$ has a neighbor in $J$, say
$v$, then $Q,s$ share $q,v$, with only one edge between the parts
$K$ and $\{p,v'\}$. Thus $N_H(Q)\cap J=\varnothing$.
This accounts for all vertices, since each lies within distance two of $p$.
The only way to complete the degrees is to add $uQ$ and the edges
within $J$ and $K$. A nonadjacent pair across $J,K$ then has
parts $\{s,u\}$ and $\{w,Q\}$, with only the edge $uQ$,
contradicting \eqref{eq:star}.

It follows that the two additional neighbors $P,Q$ of $p,q$, respectively,
lie outside the eight displayed vertices and are distinct. They are
nonadjacent: if $PQ$ is an edge, at $p,Q$ the common neighbors are
$q,P$. Each of $r,s$ is adjacent to at most one of the other two
neighbors of $Q$, since $Q$ already shares $q$ with each of $r,s$.
Neither of these two neighbors can be adjacent to both $r,s$,
as $r,s$ already share $p,q$. This contradicts \eqref{eq:star}.

Let $Z$ be the set of vertices outside these ten. Every $z\in Z$
is at distance two from both $p$ and $q$, so $z$ is adjacent to both
$P$ and $Q$. Each of $P,Q$ is adjacent to at most one
of $u,w$ and at most one of $v,v'$, since it already shares $p$ or
$q$ with $r$ and $s$. Thus $1\le |Z|\le2$. If $|Z|=2$, at $P,Q$
the parts are $\{p,X\}$ and $\{q,Y\}$ for $X,Y\in\{u,w,v,v'\}$,
with at most a matching between them, contrary to \eqref{eq:star}.

Hence $Z=\{z\}$. Each of $P,Q$ has exactly one neighbor in each of
$\{u,w\}$ and $\{v,v'\}$. As $u$ has only one remaining neighbor,
we may assume that $P$ is adjacent to $w$ and $v$.
At $r,P$ the parts are $\{q,u\}$ and $\{v,z\}$. Since
$q$ is adjacent to neither $v$ nor $z$, \eqref{eq:star} forces
$uz\in E(H)$. This exhausts the degree of $u$, and hence $Q$ is
also adjacent to $w$. Since $P,Q$ share $z,w$, the neighbor of
$Q$ in $\{v,v'\}$ is $v'$. At $s,P$ the parts are
$\{q,v'\}$ and $\{w,z\}$. Again $q$ has no neighbor in the opposite
set, so $v'$ is adjacent to both $w$ and $z$. At $s,Q$ we similarly
obtain $vw\in E(H)$. Thus $w$ has five neighbors $r,P,Q,v,v'$,
a contradiction.
\end{proof}

\begin{lemma}\label{lem:tri-free}
If $k=4$ and $R=2$, then $H$ is triangle-free.
\end{lemma}
\begin{proof}
Suppose $x_1x_2x_3$ is a triangle. For $\{i,j,l\}=\{1,2,3\}$ let
$D_i=N_H(x_i)\setminus\{x_j,x_l\}$. By Lemma~\ref{lem:diamonds}, the
three sets $D_i$ are pairwise disjoint and each has size two.
Write $W$ for the vertices outside the triangle and the three sets.
For $v\in D_i$, write $\bar v$ for the other vertex of $D_i$.
An edge between different $D_i$ will be called a cross edge.
Between each two sets these edges form a matching: a vertex in $D_i$
adjacent to both members of $D_j$ would share three neighbors with $x_j$.

Each $w\in W$ has a neighbor in each $D_i$, since $d_H(w,x_i)=2$.
If $D_i\subseteq N_H(w)$, the parts at $w,x_i$ are
$\{x_j,x_l\}$ and one vertex in each of $D_j,D_l$, giving only a
matching. Thus $w$ has exactly one neighbor in each set, and
$H[W]$ is a perfect matching on $W$. Each $D_i$ sends exactly
$|W|$ edges to $W$.

For a cross edge $vu$, $v\in D_i$, $u\in D_j$, the pair $v,x_j$
shares $x_i,u$. The parts are
\[
 \{x_l,\bar u\},\qquad N_H(v)\setminus\{x_i,u\}.
\]
If $v$ has a neighbor $t\in D_l$, then $t$ is the only neighbor
of $x_l$ in the opposite set. Hence $\bar u t\in E(H)$ by
\eqref{eq:star}. Interchanging $j,l$ also gives $u\bar t\in E(H)$.
If $vu$ is the only cross edge incident with $v$, then $x_l$ has
no neighbor in the opposite set, so $\bar u$ is adjacent to both
vertices of that set.

Suppose $v$ has two cross edges, to $u,t$ as above. The same is
then true of $u,t$, so reapplying the rule gives the $6$-cycle
$v,u,\bar t,\bar v,\bar u,t,v$. Each of its vertices needs one
more neighbor. Hence $|W|=0$ or $2$, according as the two vertices
in each $D_i$ are adjacent or not. If $W$ is empty, $v,\bar u$
are nonadjacent and share $\bar v,u,t$, a contradiction.
Otherwise write $W=\{w,w'\}$. Some consecutive vertices on the
cycle have different neighbors in $W$; relabel so that $vw,uw'$
are edges. Then $v,w'$ share $u,w$, so $t$ must be adjacent to
$w$, not $w'$. The two parts at $v,w'$ are $\{x_i,t\}$ and
$\{\bar v,\bar t\}$, with only one edge between them, contrary
to \eqref{eq:star}.

Thus each vertex is incident with at most one cross edge.
Suppose $vu$ is such an edge. If $v\bar v$ is an edge, the rule
above forces $\bar v\bar u$ as well. Then $D_i$ sends two edges
to $W$, whereas $D_l$, incident with no cross edge, sends at
least four. Hence neither $D_i$ nor $D_j$ has an internal edge.
The vertex $v$ has two neighbors in $W$, and $\bar v$ has two
or three. Since $|W|$ is even, $|W|=4$. The same count for $D_j$
shows that $u$ and $\bar u$ each have two neighbors in $W$.

By the rule at $vu$, the vertices $v,\bar u$ have the same two
neighbors in $W$. Choose one of them, say $w$, and let $w'$ be
its partner in $H[W]$. The vertex $w'$ is adjacent to both $v$
and $\bar u$ or to neither. The former would put $ww'$ in two
triangles. Hence $w'$ is adjacent to $\bar v$ and $u$.
Let $t$ be the neighbor of $w$ in $D_l$ and
$w''$ the other neighbor of $u$ in $W$ besides $w'$. Now $w,u$
share $v,w'$ and the two parts are $\{\bar u,t\}$ and
$\{x_j,w''\}$. Only $\bar u x_j$ and $tw''$ are possible between
them, contradicting \eqref{eq:star}. Thus there are no cross edges.

Counting the edges from each $D_i$ to $W$ now gives two possibilities.
If each $D_i$ spans an edge, then $|W|=4$. Any two vertices from
different sets $D_i,D_j$ must have a common neighbor in $W$. There
are four such pairs, so each has exactly one. Take an edge $ww'$
of $H[W]$. As $w,w'$ share at most one neighbor, they have different
neighbors $v,\bar v$ in some $D_i$. The pair $w,\bar v$ shares
$v,w'$. Its two parts are the neighbors of $w$ in $D_j,D_l$ and
the set consisting of $x_i$ and the other neighbor of $\bar v$
in $W$ besides $w'$. By \eqref{eq:star}, this last vertex must
be adjacent to both vertices in the first part, contradicting
uniqueness of their common neighbor in $W$.

Otherwise all three sets are independent and $|W|=6$. Some two
vertices of $W$ have the same neighbors in $D_1$ and $D_2$, since
there are only four choices. They are nonadjacent by
Lemma~\ref{lem:diamonds}, so their neighbors in $D_3$ are distinct.
Each of the two parts consists of one of these neighbors and the
corresponding partner in $H[W]$. The two neighbors in $D_3$ are
nonadjacent, as are the two partners. This leaves at most a matching
between the parts, the final contradiction to \eqref{eq:star}.
\end{proof}

\subsection{The case \texorpdfstring{$k=4$}{k = 4}: the circulant graph of order thirteen}

Devillers et al.~\cite{Devillers2025} used a computer search to find
examples of triangle-free graphs of diameter two with no $K_{2,3}$
subgraph, including a $4$-regular graph on $13$ vertices. Under our
curvature hypothesis the graph is determined by its distance layers,
as we now show.

\begin{lemma}\label{lem:unit-structure}
If $k=4$ and $R=2$, then $n=13$ and $H$ is determined up to isomorphism.
\end{lemma}
\begin{proof}
By Lemma~\ref{lem:tri-free}, $H$ is triangle-free. Whenever
$r(x,y)=2$, every $a\in A_{xy}$ has a common neighbor with $x$,
necessarily in $B_{xy}$ since $a$ has no neighbor in $C_{xy}$.
The same argument applies to $B_{xy}$. Thus $H[A_{xy},B_{xy}]$
has minimum degree at least one and is a path on four vertices
by \eqref{eq:star}.

Fix $x$ and let $T_x$ and $S_x$ consist of the vertices at
distance two from $x$ in $H$ having two and one common neighbors
with $x$, respectively. All $4\cdot3$ paths of length two from $x$
end in this layer, so
\[
 12=2|T_x|+|S_x|=n-5+|T_x|.
\]
Hence $|T_x|=17-n$ is independent of $x$ and positive since $R=2$.
For $y\in T_x$, the two vertices in $A_{xy}$ have respectively
one and two neighbors in $B_{xy}$ by the path structure above,
and none in $C_{xy}$. Thus one belongs to $S_x$ and the other to
$T_x$. In particular, $H[T_x]$ is $1$-regular, so $|T_x|$ is even
and $n$ is odd.

Distinct vertices of $T_x$ give distinct pairs of neighbors in
$N_H(x)$: otherwise a nonadjacent pair in $N_H(x)$ would share
three neighbors, including $x$. Thus $|T_x|\le6$. Moreover,
$|T_x|$ counts the $4$-cycles through $x$, by taking the vertex
opposite $x$ on each cycle. Hence $4\mid n|T_x|$. As $n$ is odd,
we obtain $|T_x|=4$, $n=13$ and $|S_x|=4$.

Label each vertex of $T_x$ by its two neighbors
in $N_H(x)$. The labels are distinct. Since $H[T_x]$ is $1$-regular
and $H$ is triangle-free, adjacent vertices of $T_x$ have disjoint
labels. The four labels therefore consist of two different pairs of
complementary two-subsets of $N_H(x)$. Their union as edges of a graph
on $N_H(x)$ is a $4$-cycle. In its cyclic order write $N_H(x)=
\{p_0,p_1,p_2,p_3\}$ and let $t_i$ have label $\{p_i,p_{i+1}\}$,
with subscripts modulo four. The matching edges are $t_it_{i+2}$.
Each $p_i$ has one neighbor $u_i\in S_x$ besides $x,t_{i-1},t_i$;
the $u_i$ are distinct by the definition of $S_x$.

Every $t_i$ has one remaining neighbor, necessarily in $S_x$.
Since each $u_i$ has one neighbor in $N_H(x)$, the degree sum on
$S_x$ leaves $(4\cdot4-4-4)/2=4$ edges within $S_x$. A
triangle-free graph on four vertices with four edges is a $4$-cycle.
Thus every $u_i$ has exactly one neighbor in $T_x$. The resulting
bijection sends $t_i$ to $u_{i+2}$ or $u_{i+3}$: the other choices
give a triangle through $p_i$ or $p_{i+1}$. If $t_i$ is matched to
$u_{i+3}$, injectivity forces $t_{i+1}$ to be matched to $u_{i+4}$.
Hence the shift is constant. Replacing $(p_i,t_i,u_i)$ by
$(p_{-i},t_{-i-1},u_{-i})$ changes a shift of three to a shift of
two. We may therefore assume that $t_i u_{i+2}\in E(H)$ for all $i$.

Finally $p_i$ and $u_{i-1}$ are nonadjacent and must have a common
neighbor. Among $x,t_{i-1},t_i,u_i$, the only possible one is $u_i$:
the unique $T_x$-neighbor of $u_{i-1}$ is $t_{i+1}$. Thus
$u_i u_{i-1}\in E(H)$ for every $i$. This fixes the cycle on $S_x$
and accounts for every edge of $H$.
\end{proof}

\begin{lemma}\label{lem:circulant}
The graph $G=\overline{C_{13}(1,5)}$ has diameter two, independence
number two and constant curvature $3/4=K_0+1/d$. Moreover, $R=2$.
\end{lemma}
\begin{proof}
Let $H=C_{13}(1,5)$. Since $n>2k$, we have $\diam(G)=2$.
The neighbors $1,5,8,12$ of $0$ in $H$ are independent, so
$\alpha(G)=2$ by translation. Multiplication by $5$ modulo $13$
permutes the differences $\pm1,\pm5$. Its orbits on the nonneighbors
of $0$ other than $0$ are $\{2,10,11,3\}$ and $\{4,7,9,6\}$.
Thus it suffices to consider two edges of $G$.

At $(0,2)$, the sets $A_{0,2}=\{3,7,10\}$ and $B_{0,2}=\{5,8,12\}$
admit the perfect matching $3\mapsto12$, $7\mapsto5$, $10\mapsto8$
in $G$, so $(r,\nu)=(1,0)$. At $(0,4)$, the only edge of $G$
between $A_{0,4}=\{3,9\}$ and $B_{0,4}=\{1,8\}$ is $\{3,1\}$,
so $(r,\nu)=(2,1)$. Hence $R=2$ and Proposition~\ref{prop:formula}
gives $\kappa_G\equiv K_0+1/d=3/4$.
\end{proof}

\begin{proof}[Proof of Theorem~\ref{thm:unit}]
Suppose that $\kappa_G\equiv K_0+1/d>0$. We have seen that $k\ge3$.
If $R=1$, then Lemma~\ref{lem:match} gives $\nu\equiv0$, so
Proposition~\ref{prop:zero} gives \textup{(i)}. If $R\ge2$, then
Lemma~\ref{lem:reduce} gives $k\in\{4,5\}$. For $k=4$, we have $R=2$;
Lemmas~\ref{lem:unit-structure} and~\ref{lem:circulant} give
\textup{(ii)}. For $k=5$, Lemma~\ref{lem:five-dir} forces $R=2$,
and Lemma~\ref{lem:pentagonal} gives \textup{(iii)}.

Conversely, Proposition~\ref{prop:zero} and
Lemmas~\ref{lem:circulant} and~\ref{lem:pentagonal} give the stated
curvature and diameter in \textup{(i)}, \textup{(ii)} and
\textup{(iii)}, respectively.
\end{proof}

\section{Proof of Theorem~\ref{thm:order}}\label{sec:order-proof}

We count walks of length two in $H$, following the classical
argument of Seidel~\cite[p.~158]{Seidel1979}; see also
Chen et al.~\cite{CHLZ2026}. To characterize equality, we first
determine the matching number for the complements of triangle-free
strongly regular graphs.

\begin{lemma}\label{lem:srg-equality}
Let $H=\overline G$ be strongly regular with parameters $(n,k,0,\mu)$,
where $1\le\mu<k$. Then $\diam(G)=2$ and $k\ge2\mu$. For each
$xy\in E(G)$, the graph $G[A_{xy},B_{xy}]$ is $(k-2\mu)$-regular
with $k-\mu$ vertices in each part, and
\[
 \kappa_G(x,y)=
 \begin{cases}
 K_0+\mu/d,&\text{if }k>2\mu,\\
 K_0,&\text{if }k=2\mu.
 \end{cases}
\]
\end{lemma}
\begin{proof}
Counting paths of length two from a fixed vertex in $H$ gives
$k(k-1)=\mu(n-k-1)$. Hence $n-2k=(k-1)(k-\mu)/\mu>0$, so
$\diam(G)=2$ by Lemma~\ref{lem:diameter}. Fix $xy\in E(G)$.
Since $r(x,y)=\mu$, each exclusive neighborhood has size $k-\mu$.
For $a\in A_{xy}$, the vertices $a,x$ are nonadjacent in $H$ and
have exactly $\mu$ common neighbors in $H$. None lies in $C_{xy}$,
since it would form a triangle with $a,y$. Thus all $\mu$ lie in
$B_{xy}$. Interchanging
$x$ and $y$ shows that $H[A_{xy},B_{xy}]$ is $\mu$-regular.
Consequently, $G[A_{xy},B_{xy}]$ is regular of degree
$(k-\mu)-\mu=k-2\mu$. As both parts are nonempty, $k\ge2\mu$.

If $k>2\mu$, counting the edges incident with any subset of one part
shows that its neighborhood is at least as large as the subset.
Hall's theorem~\cite{Hall1935} gives a perfect matching, so $\nu(x,y)=0$.
If $k=2\mu$, there are no edges between the parts in $G$, and
$\nu(x,y)=k-\mu=\mu$. The two curvature values follow from
Proposition~\ref{prop:formula}.
\end{proof}

The case $k=2\mu$ occurs for $H=C_5$. Here $k=2$ and $\mu=1$, but
$G\cong C_5$ has curvature $K_0$, so the parameter $s$ in
Theorem~\ref{thm:order} is zero.

\begin{proof}[Proof of Theorem~\ref{thm:order}]
Since $d\kappa_G(x,y)$ is an integer on every edge by
Bourne et al.~\cite[Remark~5.6]{Bourne2018} and $dK_0=d+1-k$,
the number $s$ is an integer. Suppose $s>0$. Every assignment at
$xy$ has cost at least $k-r(x,y)$, so \eqref{eq:hehl-formula} gives
\begin{equation}\label{eq:all-distances}
 s\le d\bigl(\kappa_G(x,y)-K_0\bigr)\le r(x,y).
\end{equation}
Equality on the right holds precisely when $G[A_{xy},B_{xy}]$ has
a perfect matching.

For each $x$, count the $k(k-1)$ walks of length two in $H$ from
$x$ that do not return to $x$. Those ending in $N_H(x)$ count each
edge of $H[N_H(x)]$ twice, and those ending at $y\in N_G(x)$
are counted by $r(x,y)$. Subtracting $sd$ gives
\begin{equation}\label{eq:order-local}
 k(k-1)-sd
 =2e(H[N_H(x)])+\sum_{y\in N_G(x)}\bigl(r(x,y)-s\bigr).
\end{equation}
Every term on the right is nonnegative by \eqref{eq:all-distances}.
Thus $sd\le k(k-1)$, and substituting $d=n-1-k$ gives the bound on $n$.

If $sd=k(k-1)$, then every neighborhood of $H$ is independent and
$r(x,y)=s$ on every edge of $G$. Thus $H$ is strongly regular
with parameters $(n,k,0,s)$ and \eqref{eq:all-distances} gives
$\kappa_G\equiv K_0+s/d$. We have $s<k$: otherwise
$N_H(x)=N_H(y)$ for every $xy\in E(G)$. By connectivity of $G$,
all vertices of $H$ would then have the same open neighborhood,
which is impossible since $k\ge s>0$. Lemma~\ref{lem:srg-equality}
now gives $k>2s$, as $k=2s$ would give curvature $K_0$.

Conversely, suppose that $H$ is strongly regular with parameters
$(n,k,0,s)$ and $k>2s$. By Lemma~\ref{lem:srg-equality},
$\kappa_G\equiv K_0+s/d$. Since $H$ is triangle-free and
$r(x,y)=s$ for every $xy\in E(G)$, the right-hand side of
\eqref{eq:order-local} vanishes. Thus $sd=k(k-1)$.
\end{proof}

The Clebsch graph is strongly regular with parameters
$(16,5,0,2)$~\cite[Section~2]{Godsil1995}. Its complement attains
equality in Theorem~\ref{thm:order} with $s=2$ and has constant
curvature $4/5$.

The hypothesis of Theorem~\ref{thm:order} does not force the curvature
to be constant. For example, let $P$ be the Petersen graph and let
$G=(\overline P)[K_2]$. Then $n=20$, $d=13$, $k=6$, and $K_0=8/13$.
The two vertices in each copy of $K_2$ have the same closed
neighborhood, so their edge has curvature $14/13$ by
\eqref{eq:hehl-formula}. For an edge joining distinct copies, the
two exclusive neighborhoods are obtained by doubling the vertices
in the corresponding sets for $\overline P$. Each set in $\overline P$
has size two, and the perfect matching given by
Lemma~\ref{lem:srg-equality} lifts to a perfect matching of size
four in $G$. Thus these edges have curvature $(14-4)/13=10/13$.
Here $s=2$, and Theorem~\ref{thm:order} gives $n\le22$.

When $H$ is triangle-free, a bound of Razborov \cite{Razborov2022} on the number of
common neighbors of nonadjacent vertices yields the following
curvature estimate.

\begin{corollary}\label{cor:triangle-free-complement}
Let $G$ be a connected $d$-regular graph of order $n\ge2$.
If $H=\overline G$ is triangle-free and $k=n-1-d\ge 3n/10$, then
\[
 \min_{xy\in E(G)}\kappa_G(x,y)\le \frac{n}{2d}.
\]
\end{corollary}
\begin{proof}
With $s$ as in Theorem~\ref{thm:order}, it suffices to show that
$s\le 2k-n/2$, since $dK_0=n-2k$. We may assume that $s>0$.
If $k\le n/3$, then \eqref{eq:all-distances} and
the bound of Razborov~\cite[Theorem~3.1]{Razborov2022} applied to
$H$ with edge density $k/n$ give
\[
 s\le\min_{xy\in E(G)}r(x,y)\le
 \begin{cases}
  2k-n/2, & 3n/10\le k\le 5n/16,\\
  2k/5,   & 5n/16<k\le n/3.
 \end{cases}
\]
In the second case, $2k/5<2k-n/2$.
If $k>n/3$, then $2k\le n$ since adjacent vertices of $H$ have
disjoint neighborhoods. By Theorem~\ref{thm:order},
\[
 s-\left(2k-\frac n2\right)
 \le \frac{k(k-1)}d-2k+\frac n2
 =\frac{(n-2k)(n-3k-1)}{2d}\le0. \qedhere
\]
\end{proof}

Equality holds for the complements of the Petersen and Clebsch graphs.
The graph $(\overline P)[K_2]$ shows that equality need not imply
constant curvature: its complement $P[\overline K_2]$ is triangle-free,
and its minimum curvature is $10/13=20/(2\cdot13)$.

\begin{samepage}
\begin{remark}\label{rem:order-bound}
Suppose that $k\ge3$ and $n=k^2+1$. Then $H$ is a Moore graph if and
only if $\kappa_G(x,y)\ge K_0+1/d$ for every $xy\in E(G)$. Indeed,
$n>2k$ ensures that $G$ is connected. Under the curvature bound we
have $s\ge1$, whereas Theorem~\ref{thm:order} gives
$sd\le k(k-1)=d$. Thus $s=1$ and equality holds. In particular,
$H$ is strongly regular with parameters $(k^2+1,k,0,1)$ and hence
is a Moore graph. Conversely, in a Moore graph the $k(k-1)$
paths of length two from each vertex reach all vertices at distance
two exactly once. Thus $H$ has parameters $(k^2+1,k,0,1)$, and
Theorem~\ref{thm:unit} applies.
\end{remark}
\end{samepage}

\section{Concluding remarks}\label{sec:examples}

Theorems~\ref{thm:base} and~\ref{thm:unit} classify the connected
regular graphs with constant positive Lin--Lu--Yau curvature $K_0$
or $K_0+1/d$. At the latter value, the only graphs that are not
strongly regular are $\overline{C_{13}(1,5)}$ and $C_5[\overline K_2]$.
It would be interesting to extend the classification to
$K_0+s/d>0$ for integers $s\ge2$.

The classification of nonregular graphs with constant positive
curvature is also open. For example, deleting one edge from $K_{3,3}$
gives a nonregular graph of constant curvature $2/3$~\cite{HHZ2025}.
When the end-vertices of an edge have different degrees, their
exclusive neighborhoods have different sizes, so the matching
formula in Theorem~\ref{thm:hehl-assignment} does not apply directly.

\section*{Acknowledgments}
The authors thank Professor Shiping Liu for carefully reading the
manuscript and for his helpful suggestions.

\end{document}